\documentclass[11pt]{article}
\usepackage[a4paper,margin=28mm]{geometry}
\usepackage[T1]{fontenc}
\usepackage[utf8]{inputenc}
\usepackage{lmodern}
\usepackage{microtype}
\usepackage{amsmath,amssymb,amsfonts,amsthm,mathtools,mathrsfs,bm}
\usepackage{enumitem}
\usepackage{graphicx}
\usepackage{xcolor}
\usepackage[hidelinks]{hyperref}
\usepackage[nameinlink,noabbrev,capitalise]{cleveref}
\usepackage{caption}
\usepackage{booktabs}
\usepackage{array}
\usepackage{url}
\usepackage{float}
\allowdisplaybreaks
\newtheorem{theorem}{Theorem}[section]
\newtheorem{proposition}[theorem]{Proposition}
\newtheorem{lemma}[theorem]{Lemma}
\newtheorem{corollary}[theorem]{Corollary}
\newtheorem{definition}[theorem]{Definition}
\newtheorem{remark}[theorem]{Remark}
\newtheorem{example}[theorem]{Example}

\newcommand{\C}{\mathbb{C}}
\newcommand{\R}{\mathbb{R}}

\newcommand{\A}{\mathcal{A}}
\newcommand{\B}{\mathcal{B}}

\newcommand{\NC}{\mathrm{NC}}
\newcommand{\MP}{\mathrm{MP}}
\newcommand{\Leb}{\mathrm{Leb}}
\newcommand{\1}{\mathbf{1}}
\newcommand{\law}{\mathcal{L}}

\newcommand{\dd}{\,\mathrm{d}}
\newcommand{\tr}{\tau}

\title{A multivariate free Lukacs property, free Poisson integrals, and free Dirichlet mean laws}
\author{\begin{tabular}{cc} Octavio Arizmendi\thanks{Centro de Investigaci{\'o}n en Matem{\'a}ticas. Department of Probability and Statistics. Guanajuato, M\'exico. Email: \texttt{octavius@cimat.mx}} 
& J. Armando Dom\'inguez-Molina\thanks{Universidad Aut\'onoma de Sinaloa, Facultad de Ciencias Naturales y Exactas, Culiac\'an, Sinaloa, M\'exico. Email: \texttt{jadguez@uas.edu.mx}}
\\[0.3em] 
Shuhei Nasu\thanks{Department of Mathematics, Graduate School of Science, The University of Osaka, Toyonaka, Osaka 560-0043, Japan. Email: \texttt{shuheinasu0323@gmail.com}}
& Noriyoshi Sakuma\thanks{Department of Mathematics, Graduate School of Science, The University of Osaka, Toyonaka, Osaka 560-0043, Japan. Email: \texttt{sakuma@math.sci.osaka-u.ac.jp}}
\end{tabular}}
\date{December 16, 2026}
\date{\today}

\begin{document}
\maketitle
\begin{abstract}
We reorganize two lines of ideas around the free beta-gamma relation.
First, we give an independent inductive proof of a multivariate
free Lukacs property under the assumption that the two largest
parameters have sum greater than one.
Second we study stochastic integrals with respect to the standard free Poisson process.
For a bounded non-negative function $h$ on $[0,T]$, the integral $\int_0^T h(t)\,\mathrm{d}X_t$ has free cumulants $\int_0^T h(t)^n\,\mathrm{d}t$ and is therefore a free compound Poisson law.
This gives a law-level free analogue of the Wiener-gamma representation of James, Roynette and Yor \cite{JRY08}.
For step functions on admissible partitions, the multivariate Lukacs theorem gives a normalized operator which is free from the total mass. We use this as a finite-dimensional free Dirichlet process and compute the $S$-transform of its non-negative linear statistics.
For arbitrary real weights, the corresponding normalized Wishart
mixtures still have almost sure limiting eigenvalue laws. We prove compact support bounds and convergence of moments and Stieltjes transforms, explain an exact square critical case, and include a nontrivial signed numerical benchmark.
\end{abstract}

\section{Introduction}

The classical beta-gamma relation says that if $\Gamma_1$ and $\Gamma_2$ are independent gamma random variables with common scale parameter, then
\[
\frac{\Gamma_1}{\Gamma_1+\Gamma_2}
\quad\text{and}\quad
\Gamma_1+\Gamma_2
\]
are independent.  This simple fact appears again in many places: Dirichlet distributions, matrix beta distributions, generalized gamma convolutions, and stochastic integrals with respect to the gamma process.

A particularly useful feature of this connection is that it extends naturally from gamma random variables to gamma processes. Let $(\gamma_t)_{t\geq 0}$ be a gamma process, that is, a process with independent increments such that $\gamma_t-\gamma_s$ has a gamma distribution with shape parameter $t-s$ and a common scale parameter. The normalized random measure
$$D_T(dt)=\frac{\dd\gamma_t}{\gamma_T},\qquad t\in[0,T],$$
is a Dirichlet process with base measure given by Lebesgue measure on $[0,T]$. In particular, for a measurable function $h$, the random variable
\begin{equation}\label{dirichlet mean} M_h=\int_0^T h(t) D_T(\dd t)
=\frac{\int_0^T h(t) \dd\gamma_t}{\gamma_T}
\end{equation}
is called a Dirichlet mean. Thus, the beta-gamma relation extends to a process-level decomposition: the normalized gamma process is independent of its total mass. This provides a natural probabilistic interpretation of Dirichlet means as normalized stochastic integrals.

More generally, the Wiener-gamma representation developed by James, Roynette and Yor \cite{JRY08} shows that stochastic integrals with respect to gamma processes provide a powerful framework for studying generalized gamma convolutions and their associated Dirichlet means. This connection between stochastic integration, normalization, and random means motivates us to investigate its counterpart in free probability. For another important viewpoint, see also Diaconis and Kemperman \cite{DK96}.

We are interested in exploring the free counterpart. The starting point is the observation, that in free probability, the free Poisson law, also called the Marchenko-Pastur law, plays the role of the gamma law from the perspective of the beta-gamma algebra and Dirichlet process.  Indeed, in the two-variable case, a free analogue of the Lukacs property was proved by Szpojankowski \cite{Szp15}: if $X$ and $Y$ are freely independent and have free Poisson distributions with suitable parameters, then
\[
(X+Y)^{-1/2}X(X+Y)^{-1/2}
\quad\text{and}\quad
X+Y
\]
are free.  On the random matrix side, Capitaine and Casalis \cite{CC04} showed that the same picture appears in the limit for Wishart matrices and beta matrices.

The main purpose of this paper is to put these ideas in order.
We first state the multivariate Lukacs property and prove it by reducing it to the two-variable theorem.
The hypothesis is only that the two largest free Poisson parameters have sum bigger than one.
After that, we use the free Poisson process to build free compound Poisson laws by stochastic integration.
This leads to a free analogue of the James--Roynette--Yor construction.
The analogue is complete at the level of laws, and in a mild regime on the partition it can also be realized by normalized operators.

The multivariate normalization problem considered here was studied
in Nasu's master's thesis \cite[Theorem~18]{Nasu26}, which developed
a combinatorial approach under the assumption that every
$\lambda_i>1$.
While preparing the present version, we became aware of the work
of Ejsmont, Hasebe and H\k{e}\'cka-J\k{e}draszczyk
\cite[Theorem~4.3]{EHH26}, who established the same freeness
conclusion under the weaker condition $\sum_i\lambda_i>1$.
Our inductive proof under the two-largest-parameters condition
was obtained independently.
We retain this proof as the starting point for our constructions
of normalized free Poisson integrals and free Dirichlet mean laws.

We first give an inductive proof of the following restricted form
of the multivariate free Lukacs property
(\cref{thm:multivariate-lukacs}).
Let $X_1,\dots,X_n$ be free free-Poisson variables with common scale parameter $\alpha>0$, and assume that the two largest shape parameters have sum bigger than one.
If
\[
V=X_1+\cdots+X_n,
\qquad
U_i=V^{-1/2}X_iV^{-1/2},
\quad i=1,\dots,n-1,
\]
then the unital $C^\ast$-algebra generated by $U_1,\dots,U_{n-1}$ is free from the unital $C^\ast$-algebra generated by $V$.
The proof is by induction on $n$: the induction step groups $X_1+\cdots+X_{n-1}$ and $X_n$, applies Szpojankowski's two-variable theorem \cite[Theorem 4.3]{Szp15} to this pair, and then uses standard permanence properties of freeness.

The second part of the paper develops a continuous-time counterpart of this construction and relates it with Wiener-gamma integrals. Recall that the gamma process provides a natural way of constructing generalized gamma convolutions through stochastic integration. In particular, for a suitable non-negative function $h$, the Wiener-gamma integral 
$
\int_0^T h(t)\,\dd\gamma_t
$
has a law determined by the distribution of the values of $h$ with respect to Lebesgue measure. This representation is one of the main tools in the connection between generalized gamma convolutions and Dirichlet means; see James, Roynette and Yor \cite{JRY08}.

We investigate the analogous construction for the standard free Poisson process $(X_t)_{t\geq 0}$. Given a bounded non-negative function $h$ on $[0,T]$, we consider the stochastic integral
\[
X_h=\int_0^T h(t)\,\dd X_t.
\]
The free cumulants of this integral admit a particularly simple expression:
\[
\kappa_n(X_h)=\int_0^T h(t)^n\,\dd t,
\qquad n\geq 1.
\]
Consequently, $X_h$ has a free compound Poisson distribution. This gives a natural free analogue, at the level of distributions, of the Wiener-gamma representation of James, Roynette and Yor. In particular, the law of the integral is determined by the pushforward of Lebesgue measure under $h$, in direct analogy with the classical construction.

The normalized version of this construction leads to a free analogue of the integrals as in  \eqref{dirichlet mean} representing the Dirichlet means. To explain this connection, consider first a step function
\[
h=\sum_{i=1}^m c_i\,\mathbf 1_{(t_{i-1},t_i]},
\qquad
0=t_0<t_1<\cdots<t_m=T,
\]
and write $ X_i=X_{t_i}-X_{t_{i-1}}.$
The increments $X_1,\ldots,X_m$ are freely independent free Poisson variables, and
\[
X_h=\int_0^T h(t)\,\dd X_t=\sum_{i=1}^m c_iX_i.
\]
The total mass of the process until time $T$ is
\[
V=X_1+\cdots+X_m=X_T,
\]
and its normalized components are
$
U_i=V^{-1/2}X_iV^{-1/2}
$.
Whenever the parameters of the increments satisfy the hypothesis of our multivariate Lukacs theorem, the algebra generated by the $U_i$'s is free from the algebra generated by $V$. In this case, the normalized linear statistic
\[
\sum_{i=1}^m c_iU_i=X_T^{-1/2}\left(\int_0^T h(t)\,\dd X_t \right) X_T^{-1/2}
\]
provides a finite-dimensional free Dirichlet-type random mean. We use this construction to compute the $S$-transform of these normalized linear statistics and to investigate their distributional properties.

 The free Poisson law arises as the limiting spectral distribution of Wishart matrices, and normalized Wishart-type matrices provide a natural matrix counterpart of the free beta variables appearing in the Lukacs relation. We use this connection to obtain convergence results for moments and Stieltjes transforms of normalized covariance mixtures. In addition to the theoretical statements, we discuss quantitative finite-dimensional considerations and provide numerical benchmarks illustrating the behavior of these models. We also include a numerical example involving a signed statistic, which lies outside the positive setting covered by our main results.

The paper is organized as follows.
In \cref{sec:tools} we collect the cumulant tools, the free Poisson
process, and the stochastic integral formula.
In \cref{sec:multivariate} we state and prove the multivariate
extension of Szpojankowski's theorem and compare its hypothesis with
the combinatorial approach of \cite{Nasu26}.
In \cref{sec:dirichlet} we use free Poisson stochastic integrals to
define free Dirichlet mean laws and, on admissible partitions, a
finite-dimensional free Dirichlet process.
In \cref{sec:rm} we establish the random matrix realization.
The normalized Wishart system converges whenever the total aspect
ratio is greater than one; under the stronger admissibility condition,
its limiting normalized algebra is free from the total mass.
We then treat arbitrary real weighted sums, prove convergence of
moments and Stieltjes transforms, distinguish an exact square critical
identity from a nontrivial theorem-backed signed benchmark, and
discuss finite-size errors.

\section{Basic tools}\label{sec:tools}

\subsection{Cumulants and product formulas}

Let $(\A,\tr)$ be a tracial $\ast$-probability space.  We write $\kappa_n$ for the free cumulants.
We use the following standard facts.

\begin{proposition}[Vanishing of mixed cumulants for random variables, {\cite[Theorem 11.20]{NS06}}]\label[proposition]{prop:vanish-rv}
Let $(a_i)_{i\in I}$ be random variables in $(\A,\tr)$.  Then the family is free if and only if
\[
\kappa_n(a_{i(1)},\dots,a_{i(n)})=0
\]
for every $n\ge 2$ whenever at least two indices among $i(1),\dots,i(n)$ are different.
\end{proposition}

\begin{proposition}[Vanishing of mixed cumulants for subalgebras, {\cite[Theorem 11.16]{NS06}}]\label[proposition]{prop:vanish-alg}
Let $(\A_i)_{i\in I}$ be unital subalgebras of $\A$.  Then the family $(\A_i)_{i\in I}$ is free if and only if
\[
\kappa_n(a_1,\dots,a_n)=0
\]
for every $n\ge 2$ and all $a_j\in\A_{i(j)}$, $j=1,\dots,n$, whenever at least two indices among $i(1),\dots,i(n)$ are different.
\end{proposition}

\begin{proposition}[{\cite[Proposition 2.1]{Szp15}}]\label[proposition]{prop:unit}
If one entry of a free cumulant of order at least two is the unit, then the cumulant is zero.
\end{proposition}

\begin{proposition}[Cyclicity, {\cite[Lemma 2.2]{Szp15}}]\label[proposition]{prop:cyclic}
If $\tr$ is tracial, then free cumulants are cyclic:
\[
\kappa_n(a_1,\dots,a_n)=\kappa_n(a_n,a_1,\dots,a_{n-1}).
\]
\end{proposition}

% \begin{proposition}[Product formula, {\cite[Lemma 2.3]{Szp15}}]\label[proposition]{prop:product}
% For $a_1,\dots,a_{n+1}\in \A$,
% \[
% \kappa_n(a_1a_2,a_3,\dots,a_{n+1})
% =\sum_{\pi\in \NC(n+1)\, :\, \pi\vee \sigma_{n+1}=1_{n+1}}
% \kappa_\pi(a_1,a_2,\dots,a_{n+1}),
% \]
% where $\sigma_{n+1}=\{\{1,2\},\{3\},\dots,\{n+1\}\}$.
% \end{proposition}

\begin{proposition}[General product formula, {\cite[Theorem 11.12]{NS06}}]\label[proposition]{prop:product-general}
Let $a_1,\dots,a_M\in\A$ and let $0=m_0<m_1<\cdots<m_N=M$.
Put $b_j:=a_{m_{j-1}+1}\cdots a_{m_j}$ for $j=1,\dots,N$, and let $\sigma\in\NC(M)$ be the interval partition whose blocks are $\{m_{j-1}+1,\dots,m_j\}$.
Then
\[
\kappa_N(b_1,\dots,b_N)
=\sum_{\pi\in\NC(M)\,:\,\pi\vee\sigma=1_M}\kappa_\pi(a_1,\dots,a_M).
\]
\end{proposition}

% We also need the special cumulants that appear in Szpojankowski's proof.

% \begin{proposition}[{\cite[Proposition 3.1]{Szp15}}]\label[proposition]{prop:inverse-cumulants}
% Let $(\A,\tr)$ be a $C^\ast$-probability space where $\tr$ is faithful and tracial. Let $X\in\A$ with $X\sim \MP(\lambda,1)$ and $\lambda>1$.  Then $X$ is invertible and, for any $m\ge 1$,
% \[
% \kappa_{i_1+\cdots+i_m+m}
% \bigl(X^{-1},\underbrace{X,\dots,X}_{i_1},X^{-1},\dots,X^{-1},\underbrace{X,\dots,X}_{i_m}\bigr)
% \]
% vanishes if one of the integers $i_1,\dots,i_m$ is larger than $1$, and equals
% \[
% (-1)^{i_1+\cdots+i_m}\,\kappa_m(X^{-1})
% \]
% if all $i_j\in\{0,1\}$.
% \end{proposition}

Finally, we record the two-variable free Lukacs property.  It is the base of the induction in \cref{sec:multivariate}.

\begin{proposition}[Two-variable free Lukacs property, {\cite[Theorem 4.3]{Szp15}}]\label[proposition]{prop:szp2}
Let $(\A,\tr)$ be a $C^\ast$-probability space where $\tr$ is faithful and tracial.
Let $X$ and $Y$ be free random variables with $X\sim\MP(\lambda_1,\alpha)$ and $Y\sim\MP(\lambda_2,\alpha)$ for some $\alpha>0$, and assume $\lambda_1+\lambda_2>1$.
Then
\[
U:=(X+Y)^{-1/2}X(X+Y)^{-1/2}
\quad\text{and}\quad
V:=X+Y
\]
are free.
\end{proposition}

\subsection{Free Poisson laws and the free Poisson process}

For $\lambda,\alpha>0$, the free Poisson law $\MP(\lambda,\alpha)$ is the compactly supported probability measure on $[0,\infty)$ with density
\[
\max\{1-\lambda,0\}\,\delta_0
+\frac{\sqrt{\bigl(\alpha(1+\sqrt{\lambda})^2-x\bigr)\bigl(x-\alpha(1-\sqrt{\lambda})^2\bigr)}}{2\pi \alpha x}
\1_{[\alpha(1-\sqrt{\lambda})^2,\,\alpha(1+\sqrt{\lambda})^2]}(x)\,\dd x.
\]
Its free cumulants are
\[
\kappa_n\bigl(\MP(\lambda,\alpha)\bigr)=\lambda\alpha^n,\qquad n\ge 1.
\]
If $\lambda>1$, the law has no atom at $0$ and its support does not touch $0$; hence the random variable is invertible when the state is faithful (see \cref{lem:spectrum} below).

A \emph{standard free Poisson process} is a free L\'evy process $(X_t)_{t\ge 0}$ such that $X_0=0$ and
\[
X_t-X_s\sim \MP(t-s,1),\qquad 0\le s<t.
\]
The increments over disjoint intervals are free.
A standard free Poisson process can be realized on a tracial $W^\ast$-probability space; see Biane \cite{B98} for processes with free increments and Barndorff-Nielsen--Thorbj\o rnsen \cite{BT03} for the free L\'evy-process framework.
From now on we fix such a realization: whenever stochastic integrals are discussed, $(\A,\tr)$ denotes the von Neumann algebra generated by the process, with its faithful normal tracial state.

\subsection{Free Poisson stochastic integrals}

We now fix $T>0$.
For a real-valued step function
\[
h=\sum_{j=1}^m c_j\,\1_{(t_{j-1},t_j]},
\qquad
c_j\in\R,
\qquad
0=t_0<t_1<\cdots<t_m=T,
\]
we define
\[
\Pi_T(h):=\int_0^T h(t)\,\dd X_t
:=\sum_{j=1}^m c_j\,(X_{t_j}-X_{t_{j-1}}).
\]
For the free compound Poisson and $S$-transform results below, we
restrict to non-negative integrands.

\begin{proposition}\label[proposition]{prop:integral-cumulants}
Let $h:[0,T]\to[0,\infty)$ be bounded and Borel.  Then $\Pi_T(h)$ is well defined as an $L^2(\tr)$-limit of step approximations, and it belongs to the von Neumann algebra $\A$ generated by the process.  Moreover, for every $n\ge 1$,
\[
\kappa_n\bigl(\Pi_T(h)\bigr)=\int_0^T h(t)^n\,\dd t.
\]
Hence
\begin{equation}\label{eq:R-integral}
R_{\Pi_T(h)}(z)=\int_0^T \frac{h(t)}{1-h(t)z}\,\dd t
\end{equation}
for $z$ near $0$.
\end{proposition}

\begin{proof}
We work in the finite von Neumann algebra $\A$ generated by the free Poisson process, with its faithful normal trace $\tr$; the map $\Pi_T$ is linear on the space of real-valued step functions.
Choose step functions $h_N$ with $0\le h_N\le\|h\|_\infty$ and $h_N\to h$ almost everywhere.
Such $h_N$ exist: step functions are dense in $L^1([0,T])$, an $L^1$-convergent sequence has an almost everywhere convergent subsequence, and truncation at $0$ and at $\|h\|_\infty$ preserves both properties.
By dominated convergence, $h_N\to h$ in $L^p([0,T])$ for every finite $p$.

For real step functions $f$ and $g$, freeness of the increments and multilinearity give
\[
\kappa_n\bigl(\Pi_T(g)\bigr)=\sum_j c_{j}^n(t_{j}-t_{j-1})=\int_0^T g(t)^n\,\dd t
\]
for step $g=\sum_j c_j\1_{(t_{j-1},t_j]}$, and hence
\[
\|\Pi_T(f)-\Pi_T(g)\|_{2,\tr}^2
=\int_0^T \bigl(f(t)-g(t)\bigr)^2\,\dd t
+\Bigl(\int_0^T \bigl(f(t)-g(t)\bigr)\,\dd t\Bigr)^2.
\]
Thus $(\Pi_T(h_N))_N$ is Cauchy in $L^2(\A,\tr)$, and the limit does not depend on the chosen approximating sequence.
For non-negative step functions $g$ one has
\[
0\le \Pi_T(g)\le \|g\|_\infty\,X_T,
\]
because each increment of the free Poisson process is positive.
Hence
\[
\|\Pi_T(h_N)\|\le\|h\|_\infty\,\|X_T\|=\|h\|_\infty\,(1+\sqrt T)^2.
\]
The operator-norm ball of a finite von Neumann algebra is closed under $L^2$-convergence, so the limit belongs to $\A$; we denote it by $\Pi_T(h)$.

For each fixed $r\ge1$, the uniform norm bound and the $L^2$-convergence imply moment convergence.
Indeed,
\[
a_N^r-a^r=\sum_{k=0}^{r-1}a_N^k\,(a_N-a)\,a^{r-1-k},
\]
and the Cauchy--Schwarz inequality for $\tr$ gives $\tr(a_N^r)\to\tr(a^r)$ whenever $a_N\to a$ in $L^2$ and the $a_N$ are uniformly bounded in norm.
Since free cumulants are polynomials in moments,
\[
\kappa_r\bigl(\Pi_T(h)\bigr)
=\lim_{N\to\infty}\kappa_r\bigl(\Pi_T(h_N)\bigr)
=\lim_{N\to\infty}\int_0^T h_N(t)^r\,\dd t
=\int_0^T h(t)^r\,\dd t.
\]
Finally, \cref{eq:R-integral} follows by summing the cumulant series near $0$.
\end{proof}

For later use we normalize the image of Lebesgue measure.

\begin{definition}
For bounded Borel $h:[0,T]\to[0,\infty)$ we define a probability measure on $[0,\infty)$ by
\[
\nu_{h,T}:=\frac1T\, h_{\#}(\Leb\vert_{[0,T]}).
\]
Equivalently,
\[
\int_{[0,\infty)} f(x)\,\nu_{h,T}(\dd x)
=\frac1T\int_0^T f(h(t))\,\dd t
\]
for every bounded Borel function $f$.
\end{definition}

Then \cref{eq:R-integral} becomes
\begin{equation}\label{eq:R-by-nu}
R_{\Pi_T(h)}(z)=T\int_{[0,\infty)}\frac{x}{1-xz}\,\nu_{h,T}(\dd x)
=\frac{T}{z}\,\Psi_{\nu_{h,T}}(z),
\end{equation}
where
\[
\Psi_\mu(z):=\int_{[0,\infty)} \frac{xz}{1-xz}\,\mu(\dd x)
\]
for $z$ near $0$ and $\chi_\mu$ denotes its local inverse.
Thus $\Pi_T(h)$ is the free compound Poisson law with rate $T$ and jump law $\nu_{h,T}$.

We use the following convention.
Whenever the local inverse $\chi_\mu$ appears, we assume that $\mu$ has positive first moment; since $\Psi_\mu'(0)=\int x\,\mu(\dd x)$, this is exactly what makes $\Psi_\mu$ invertible near $0$.
For probability measures on $[0,\infty)$ this is equivalent to $\mu\ne\delta_0$.
In particular, for $\mu=\nu_{h,T}$ it means that $h$ is positive on a set of positive Lebesgue measure.
The hypotheses of \cref{prop:S-normalized} and \cref{def:dir-law} are to be read with this convention.

\begin{remark}\label[remark]{rem:quantile}
If $\nu$ is a compactly supported probability measure on $[0,\infty)$ and $F_\nu^{-1}$ is its right continuous quantile function, then
\[
h_\nu(t):=F_\nu^{-1}(t/T),\qquad 0\le t\le T,
\]
satisfies $\nu_{h_\nu,T}=\nu$.  Hence
\[
R_{\Pi_T(h_\nu)}(z)=\frac{T}{z}\,\Psi_\nu(z).
\]
This is the free Poisson analogue of the Wiener-gamma integral representation in \cite{JRY08}.
\end{remark}

\section{Extension of Szpojankowski's result}\label{sec:multivariate}

In this section we state and prove the multivariate free Lukacs property.
The proof is short.
We reduce the general case to the two-variable theorem (\cref{prop:szp2}) by induction on the number of variables, using only standard permanence properties of freeness.
A related combinatorial approach under stronger assumptions is
discussed in \cref{rem:hypothesis}.

Throughout this section, freeness of \emph{sets} of random variables means freeness of the unital algebras they generate.
For a subset $S\subset\A$ of a $C^\ast$-algebra $\A$ we write $C^\ast(S)$ for the unital $C^\ast$-subalgebra generated by $S$.

\begin{theorem}[Multivariate free Lukacs property]\label{thm:multivariate-lukacs}
Let $(\A,\tr)$ be a $C^\ast$-probability space where $\tr$ is faithful and tracial.
Let $X_1,\dots,X_n$ ($n\ge2$) be free random variables with
\[
X_i\sim \MP(\lambda_i,\alpha),\qquad i=1,\dots,n,
\]
for some $\alpha>0$.
Assume that the two largest parameters have sum bigger than one; after relabeling we may and do assume
\begin{equation}\label{eq:main-hyp}
\lambda_1\ge\lambda_2\ge\cdots\ge\lambda_n
\qquad\text{and}\qquad
\lambda_1+\lambda_2>1.
\end{equation}
Put $\Lambda:=\lambda_1+\cdots+\lambda_n$ and $V:=X_1+\cdots+X_n$.
Then $\Lambda>1$ and $V$ is positive and invertible, as verified at the beginning of the proof below.
Thus the variables
\[
U_i:=V^{-1/2}X_iV^{-1/2},\qquad i=1,\dots,n-1,
\]
are well defined.
The unital $C^\ast$-algebra generated by $\{U_1,\dots,U_{n-1}\}$ is free from the unital $C^\ast$-algebra generated by $V$.
\end{theorem}

The conclusion is a two-algebra freeness statement: no mutual freeness among $U_1,\dots,U_{n-1}$ is asserted; see \cref{rem:statement-form}.

\begin{remark}\label[remark]{rem:statement-form}
We do not claim that $U_1,\dots,U_{n-1}$ are free among themselves.
In fact, put $U_n:=V^{-1/2}X_nV^{-1/2}$, so that $U_1+\cdots+U_n=1$.
If the full family $U_1,\dots,U_n$ were free, then by \cref{prop:vanish-rv} and multilinearity
\[
0=\kappa_2(1,1)=\kappa_2(U_1+\cdots+U_n)=\sum_{i=1}^n\kappa_2(U_i),
\]
and each variance $\kappa_2(U_i)$ is non-negative, so every $U_i$ would be a constant by faithfulness.
Then $X_i=c_iV$ for some $c_i\ge0$, and comparing first and second free cumulants gives $\lambda_i=c_i\Lambda$ and $\lambda_i=c_i^2\Lambda$ with $\Lambda:=\lambda_1+\cdots+\lambda_n$, so $c_i\in\{0,1\}$, which is impossible when $n\ge2$ and all $\lambda_i>0$.
This mirrors the classical fact that the coordinates of a Dirichlet vector are not independent, while the whole vector is independent of the total sum.
Note also that $U_n=1-U_1-\cdots-U_{n-1}$ lies in the algebra generated by $U_1,\dots,U_{n-1}$, so the conclusion of \cref{thm:multivariate-lukacs} does not depend on which variable is dropped, nor on the labeling.
\end{remark}

\begin{remark}\label[remark]{rem:hypothesis}
The thesis \cite[Theorem~18]{Nasu26} develops a combinatorial approach to the multivariate free Lukacs property under the stronger assumption that every $\lambda_i>1$. The proof in the present paper instead uses an induction based on the two-variable theorem and yields the weaker condition \cref{eq:main-hyp}; for example, $\lambda_1=0.9$ and $\lambda_2=0.2$ are allowed.

The natural minimal condition is
\[
\Lambda=\lambda_1+\cdots+\lambda_n>1,
\]
which is exactly the condition making the total variable $V$
invertible.
Under the sole condition $\Lambda>1$, this freeness conclusion
follows from \cite[Theorem~4.3]{EHH26}.
Our inductive proof uses the stronger assumption
\cref{eq:main-hyp}.
\end{remark}

\subsection{Auxiliary lemmas}

The lemmas in this subsection are standard permanence properties.
We include short proofs to keep the paper self-contained.
For an element $a$ of a unital $C^\ast$-algebra we write $\operatorname{sp}(a)$ for the spectrum of $a$.

\begin{lemma}[Spectrum and support]\label[lemma]{lem:spectrum}
Let $(\A,\tr)$ be a $C^\ast$-probability space with $\tr$ faithful, let $a=a^\ast\in\A$, and let $\mu_a$ be the distribution of $a$, that is, the unique probability measure on $\R$ with $\tr(f(a))=\int f\,\dd\mu_a$ for all continuous $f$.
Then the support of $\mu_a$ equals $\operatorname{sp}(a)$.
In particular, if $X\sim\MP(\lambda,1)$ with $\lambda>1$, then
\[
\operatorname{sp}(X)=\bigl[(\sqrt\lambda-1)^2,(\sqrt\lambda+1)^2\bigr],
\]
so $X\ge(\sqrt\lambda-1)^2\,1>0$, $X$ is invertible, and $X^{-1},X^{\pm1/2}\in C^\ast(\{X\})$.
For any $\lambda>0$, $X\sim\MP(\lambda,1)$ satisfies $X\ge0$.
\end{lemma}

\begin{proof}
The inclusion $\operatorname{supp}(\mu_a)\subset\operatorname{sp}(a)$ is standard.
Conversely, let $x\in\operatorname{sp}(a)$ and let $O$ be an open set containing $x$.
Choose a continuous function $f$ with $0\le f\le1$, $f(x)=1$, and $f=0$ outside $O$.
The continuous functional calculus is isometric, so $\|f(a)\|=\sup_{\operatorname{sp}(a)}f\ge1$ and in particular $f(a)\ne0$.
Put $g:=f(a)^{1/2}$; then $g\ne0$ and
\[
\mu_a(O)\ge\int f\,\dd\mu_a=\tr(f(a))=\tr(g^\ast g)>0
\]
by faithfulness.
Hence $x\in\operatorname{supp}(\mu_a)$.
The remaining statements follow from the description of $\MP(\lambda,1)$ in \cref{sec:tools} and the continuous functional calculus.
\end{proof}

\begin{lemma}[Sums of free free Poisson variables]\label[lemma]{lem:sum-mp}
Let $X$ and $Y$ be free with $X\sim\MP(\lambda,1)$ and $Y\sim\MP(\lambda',1)$.
Then $X+Y\sim\MP(\lambda+\lambda',1)$.
\end{lemma}

\begin{proof}
By multilinearity and \cref{prop:vanish-rv}, all mixed terms vanish and
\[
\kappa_m(X+Y)=\kappa_m(X)+\kappa_m(Y)=\lambda+\lambda',\qquad m\ge1.
\]
The distribution of a bounded self-adjoint element is compactly supported, so it is determined by its moments and hence by its free cumulants.
The law $\MP(\lambda+\lambda',1)$ has the same cumulants.
\end{proof}

\begin{lemma}[Freeness passes to norm closures]\label[lemma]{lem:closure}
Let $(\A_i)_{i\in I}$ be a free family of unital $\ast$-subalgebras of a $C^\ast$-probability space $(\A,\tr)$.
Then the family of norm closures $(\overline{\A_i})_{i\in I}$ is free.
\end{lemma}

\begin{proof}
Let $b_1\cdots b_k$ be an alternating product with $b_j\in\overline{\A_{i_j}}$, $i_j\ne i_{j+1}$, and $\tr(b_j)=0$.
Fix $\varepsilon>0$ and choose $a_j\in\A_{i_j}$ with $\|a_j-b_j\|\le\varepsilon$.
Put $a_j^\circ:=a_j-\tr(a_j)1\in\A_{i_j}$.
Since $|\tr(x)|\le\|x\|$, we get $\tr(a_j^\circ)=0$ and $\|a_j^\circ-b_j\|\le2\varepsilon$.
Freeness gives $\tr(a_1^\circ\cdots a_k^\circ)=0$.
Multiplication and $\tr$ are norm continuous, so letting $\varepsilon\to0$ yields $\tr(b_1\cdots b_k)=0$.
\end{proof}

\begin{lemma}[Grouping]\label[lemma]{lem:grouping}
Let $(\A_i)_{i\in I}$ be a free family of unital subalgebras of $(\A,\tr)$, and let $I=I_1\sqcup I_2$ with $I_1,I_2$ non-empty.
Let $\B_k$ be the unital algebra generated by $\bigcup_{i\in I_k}\A_i$, for $k=1,2$.
Then $\B_1$ and $\B_2$ are free.
\end{lemma}

\begin{proof}
By \cref{prop:vanish-alg} it suffices to show that $\kappa_N(b_1,\dots,b_N)=0$ whenever $N\ge2$, each entry lies in $\B_1$ or $\B_2$, and both algebras occur among the entries.
Every element of $\B_k$ is a linear combination of the unit and of words $a_1\cdots a_r$ whose letters lie in the algebras $\A_i$ with $i\in I_k$; for each letter we fix such an index $i$ and call it the \emph{label} of the letter.
If some entry is a scalar multiple of the unit, the cumulant vanishes by \cref{prop:unit}.
So, by multilinearity, we may assume that every entry $b_j$ is a word as above.

Concatenate the letters of $b_1,\dots,b_N$ into one string $a_1,\dots,a_M$, and let $\sigma\in\NC(M)$ be the interval partition whose blocks are the letter groups of $b_1,\dots,b_N$.
By \cref{prop:product-general},
\[
\kappa_N(b_1,\dots,b_N)=\sum_{\pi\in\NC(M)\,:\,\pi\vee\sigma=1_M}\kappa_\pi(a_1,\dots,a_M).
\]
Fix such a $\pi$ and suppose $\kappa_\pi(a_1,\dots,a_M)\ne0$.
The value $\kappa_\pi$ is a product of cumulants, one for each block of $\pi$, with the letters of that block as entries.
If a block contains two letters with different labels, its cumulant vanishes by \cref{prop:vanish-alg} applied to the free family $(\A_i)_{i\in I}$.
Hence every block of $\pi$ carries one single label, which lies in $I_1$ or in $I_2$.

Call a block of $\sigma$ a $\B_1$-group or a $\B_2$-group according to which algebra the word $b_j$ was taken from; every letter in a $\B_1$-group has its label in $I_1$, and similarly for $\B_2$.
Consequently, a block of $\pi$ with label in $I_1$ meets only $\B_1$-groups, and a block with label in $I_2$ meets only $\B_2$-groups.
In the join $\pi\vee\sigma$, two groups can only be connected through a chain of blocks of $\pi$, so no $\B_1$-group is connected to a $\B_2$-group.
Both types of groups occur, so $\pi\vee\sigma\ne1_M$, a contradiction.
Therefore every term of the sum vanishes.
\end{proof}

\begin{lemma}[Associativity of freeness]\label[lemma]{lem:assoc}
Let $\mathcal{N}_1,\mathcal{N}_2,\mathcal{N}_3$ be unital subalgebras of $(\A,\tr)$.
Assume that $\mathcal{N}_1$ and $\mathcal{N}_2$ are free, and that the unital algebra generated by $\mathcal{N}_1\cup\mathcal{N}_2$ is free from $\mathcal{N}_3$.
Then $(\mathcal{N}_1,\mathcal{N}_2,\mathcal{N}_3)$ is a free family.
In particular, by \cref{lem:grouping}, the unital algebra generated by $\mathcal{N}_3\cup\mathcal{N}_1$ is free from $\mathcal{N}_2$, and $\mathcal{N}_1$ is free from the unital algebra generated by $\mathcal{N}_2\cup\mathcal{N}_3$.
\end{lemma}

\begin{proof}
By \cref{prop:vanish-alg} it suffices to show that every mixed cumulant with entries taken from $\mathcal{N}_1$, $\mathcal{N}_2$, $\mathcal{N}_3$ (each entry labeled by one of the three algebras, with at least two labels present) vanishes.
If the label $\mathcal{N}_3$ occurs together with $\mathcal{N}_1$ or $\mathcal{N}_2$, view every entry with label $\mathcal{N}_1$ or $\mathcal{N}_2$ as an element of the algebra generated by $\mathcal{N}_1\cup\mathcal{N}_2$; the cumulant is then a mixed cumulant of the free pair $(\mathrm{alg}(\mathcal{N}_1\cup\mathcal{N}_2),\mathcal{N}_3)$ and vanishes by \cref{prop:vanish-alg}.
If only the labels $\mathcal{N}_1$ and $\mathcal{N}_2$ occur, and both are present, the cumulant vanishes because $\mathcal{N}_1$ and $\mathcal{N}_2$ are free.
\end{proof}

\begin{lemma}[Conjugation by a unitary from the other algebra]\label[lemma]{lem:conjugation}
Let $(\A,\tr)$ be a $C^\ast$-probability space with $\tr$ tracial, and let $\mathcal{Q},\B$ be unital $\ast$-subalgebras which are free.
Let $u\in\B$ be unitary.
Then $u^\ast\mathcal{Q}u$ and $\B$ are free.
\end{lemma}

\begin{proof}
Let $\Psi(x):=u^\ast xu$.
Then $\Psi$ is a $\ast$-automorphism of $\A$ and $\tr\circ\Psi=\tr$, because $\tr(u^\ast xu)=\tr(xuu^\ast)=\tr(x)$.
Hence, by the moment--cumulant formula, $\Psi$ preserves free cumulants:
\[
\kappa_m(\Psi(a_1),\dots,\Psi(a_m))=\kappa_m(a_1,\dots,a_m),\qquad m\ge1.
\]
Moreover $\Psi(\mathcal Q)=u^\ast\mathcal Q u$ and $\Psi(\B)=u^\ast\B u=\B$, since $u,u^\ast\in\B$.
Take a mixed cumulant with entries from $u^\ast\mathcal Q u$ and $\B$, with both types occurring.
Writing each entry as $\Psi(a_j)$ with $a_j\in\mathcal Q$ for entries from $u^\ast\mathcal Q u$ and $a_j\in\B$ for entries from $\B$, the cumulant equals $\kappa_m(a_1,\dots,a_m)$, which is a mixed cumulant of the free pair $(\mathcal Q,\B)$.
It is therefore zero, and $u^\ast\mathcal Q u$ is free from $\B$.
\end{proof}

\begin{lemma}[Polar decomposition of an invertible element]\label[lemma]{lem:polar}
Let $G$ be an invertible element of a unital $C^\ast$-algebra.
Then $G^\ast G$ is positive and invertible, the element $u:=G(G^\ast G)^{-1/2}$ is unitary, and $G=u(G^\ast G)^{1/2}$.
\end{lemma}

\begin{proof}
$G^\ast G$ is positive, and it is invertible because $G$ is.
Put $P:=(G^\ast G)^{1/2}$, a positive invertible element, and $u:=GP^{-1}$.
Then $u^\ast u=P^{-1}G^\ast GP^{-1}=1$ and $uu^\ast=G(G^\ast G)^{-1}G^\ast=GG^{-1}(G^\ast)^{-1}G^\ast=1$, so $u$ is unitary, and $uP=G$.
\end{proof}

\subsection{Proof of the theorem}

\begin{proof}[Proof of \cref{thm:multivariate-lukacs}]
\emph{Step 0: well-definedness and reduction to $\alpha=1$.}
Let $\Lambda:=\lambda_1+\cdots+\lambda_n$.
Since $\Lambda\ge\lambda_1+\lambda_2>1$, the total parameter is larger than one.
Put $X_i':=\alpha^{-1}X_i$.
Then the variables $X_1',\dots,X_n'$ are still free and satisfy $X_i'\sim\MP(\lambda_i,1)$, because
$\kappa_m(X_i')=\alpha^{-m}\lambda_i\alpha^m=\lambda_i$ for every $m\ge1$.
By additivity of free cumulants, as in \cref{lem:sum-mp},
\[
V':=X_1'+\cdots+X_n'=\alpha^{-1}V\sim\MP(\Lambda,1).
\]
Since $\Lambda>1$, \cref{lem:spectrum} gives $V'\ge(\sqrt{\Lambda}-1)^2 1>0$.
Thus $V$ is positive and invertible, and the variables $U_i=V^{-1/2}X_iV^{-1/2}$ are well defined.
Also $C^\ast(\{V'\})=C^\ast(\{V\})$, and
\[
(V')^{-1/2}X_i'(V')^{-1/2}
=\alpha^{1/2}V^{-1/2}\,\alpha^{-1}X_i\,\alpha^{1/2}V^{-1/2}
=U_i.
\]
Therefore proving the theorem for $X_1',\dots,X_n'$ with scale parameter $1$ proves the original statement.
Hence, from now on, we assume $\alpha=1$.

We prove the theorem by induction on $n$.

\emph{Base case $n=2$.}
Since $\lambda_1+\lambda_2>1$, \cref{prop:szp2} says that $U_1$ and $V$ are free, and \cref{lem:closure} upgrades this to freeness of the generated $C^\ast$-algebras.

\emph{Induction step.}
Let $n\ge3$ and assume the theorem for $n-1$ variables.
Write
\[
W:=X_1+\cdots+X_{n-1},
\qquad\text{so that}\qquad
V=W+X_n.
\]
By \cref{lem:sum-mp} and induction on the number of summands,
\[
W\sim\MP(\Lambda',1),
\qquad
\Lambda':=\lambda_1+\cdots+\lambda_{n-1}\ \ge\ \lambda_1+\lambda_2>1,
\]
and $V\sim\MP(\Lambda,1)$ with $\Lambda:=\Lambda'+\lambda_n>1$.
By \cref{lem:spectrum}, $W\ge(\sqrt{\Lambda'}-1)^2\,1>0$ and each $X_i\ge0$, so
\[
V=W+X_n\ \ge\ W\ \ge\ (\sqrt{\Lambda'}-1)^2\,1>0.
\]
In particular $W$ and $V$ are invertible, and all functions of $W$ and $V$ used below are given by the continuous functional calculus.
Recall that a unital $C^\ast$-subalgebra is inverse closed, so the functional calculus of an element stays inside every unital $C^\ast$-subalgebra containing that element.

Define
\[
D_i':=W^{-1/2}X_iW^{-1/2}\quad (i=1,\dots,n-1),
\qquad
\mathcal{Q}_0:=C^\ast(\{D_1',\dots,D_{n-1}'\}),
\qquad
\B:=C^\ast(\{W,X_n\}),
\]
and note that $D_1'+\cdots+D_{n-1}'=1$ and $X_i=W^{1/2}D_i'W^{1/2}$ for $i\le n-1$.

\emph{Step 1: $\mathcal{Q}_0$ is free from $\B$.}
The variables $X_1,\dots,X_{n-1}$ satisfy the induction hypothesis, since their two largest parameters are still $\lambda_1$ and $\lambda_2$.
Hence
\[
C^\ast(\{D_1',\dots,D_{n-2}'\})
\quad\text{is free from}\quad C^\ast(\{W\}).
\]
Because $D_{n-1}'=1-D_1'-\cdots-D_{n-2}'$, we have
\[
\mathcal Q_0=C^\ast(\{D_1',\dots,D_{n-1}'\})=C^\ast(\{D_1',\dots,D_{n-2}'\}),
\]
and therefore $\mathcal Q_0$ is free from $C^\ast(\{W\})$.

Let $\mathcal M:=C^\ast(\{X_1,\dots,X_{n-1}\})$.
Since $W\in\mathcal M$ and $W^{-1/2}\in\mathcal M$ by inverse closedness, also $D_i'=W^{-1/2}X_iW^{-1/2}\in\mathcal M$; hence
\[
\mathcal Q_0\vee C^\ast(\{W\})\subset \mathcal M,
\]
where $\vee$ denotes the unital algebra generated by the two displayed algebras.
The algebras $C^\ast(\{X_1\}),\dots,C^\ast(\{X_n\})$ are free by \cref{lem:closure}, so grouping the first $n-1$ of them (\cref{lem:grouping}) and then taking norm closures (\cref{lem:closure} again) gives that $\mathcal M$ is free from $C^\ast(\{X_n\})$.
Consequently the subalgebra $\mathcal Q_0\vee C^\ast(\{W\})$ is free from $C^\ast(\{X_n\})$.
Thus the hypotheses of \cref{lem:assoc} are satisfied for
\[
(\mathcal N_1,\mathcal N_2,\mathcal N_3)
=\bigl(\mathcal Q_0, C^\ast(\{W\}), C^\ast(\{X_n\})\bigr).
\]
It follows that the three algebras form a free family.
Grouping $C^\ast(\{W\})$ with $C^\ast(\{X_n\})$ and then passing to the norm closure yields
\[
\mathcal Q_0\quad\text{is free from}\quad C^\ast(\{W,X_n\})=\B.
\]

\emph{Step 2: transport by a unitary of $\B$.}
Put
\[
U_W:=V^{-1/2}WV^{-1/2},
\qquad
G:=W^{1/2}V^{-1/2}.
\]
Both lie in $\B$, since $W,V\in\B$ and $\B$ is inverse closed.
$G$ is invertible and $G^\ast G=V^{-1/2}WV^{-1/2}=U_W$, so $U_W$ is positive and invertible.
By \cref{lem:polar}, $u:=GU_W^{-1/2}\in\B$ is unitary and $G=uU_W^{1/2}$.
By Step~1 and \cref{lem:conjugation},
\[
\mathcal{Q}:=u^\ast\,\mathcal{Q}_0\,u
\quad\text{is free from}\quad
\B.
\]

\emph{Step 3: rewriting the $U_i$.}
For $i=1,\dots,n-1$,
\[
U_i=V^{-1/2}X_iV^{-1/2}
=V^{-1/2}W^{1/2}\,D_i'\,W^{1/2}V^{-1/2}
=G^\ast D_i'G
=U_W^{1/2}\,(u^\ast D_i'u)\,U_W^{1/2}.
\]
Since $u^\ast D_i'u\in\mathcal{Q}$ and $U_W^{1/2}\in C^\ast(\{U_W\})$, we get
\[
C^\ast(\{U_1,\dots,U_{n-1}\})\ \subset\ C^\ast\bigl(\mathcal{Q}\cup\{U_W\}\bigr).
\]

\emph{Step 4: the two-variable input.}
From Step~1 we know, in particular, that $\mathcal M=C^\ast(\{X_1,\dots,X_{n-1}\})$ is free from $C^\ast(\{X_n\})$.
Since $W\in\mathcal M$, the subalgebras $C^\ast(\{W\})$ and $C^\ast(\{X_n\})$ are free.
Moreover $W\sim\MP(\Lambda',1)$ and $X_n\sim\MP(\lambda_n,1)$, with $\Lambda'+\lambda_n=\Lambda>1$.
Applying the two-variable Lukacs theorem, \cref{prop:szp2}, to the pair $(W,X_n)$ gives that
\[
U_W=V^{-1/2}WV^{-1/2}
\quad\text{and}\quad V=W+X_n
\]
are free.
After passing to norm closures, this is exactly
\[
C^\ast(\{U_W\})\quad\text{is free from}\quad C^\ast(\{V\}).
\]

\emph{Step 5: assembly.}
Set
\[
\mathcal N_1:=C^\ast(\{U_W\}),\qquad
\mathcal N_2:=C^\ast(\{V\}),\qquad
\mathcal N_3:=\mathcal Q.
\]
Step~4 gives that $\mathcal N_1$ and $\mathcal N_2$ are free.
Also $\mathcal N_1,\mathcal N_2\subset\B$, and Step~2 gives that $\mathcal Q$ is free from $\B$.
Therefore the unital algebra generated by $\mathcal N_1\cup\mathcal N_2$ is a subalgebra of $\B$ and is free from $\mathcal N_3$.
Thus \cref{lem:assoc} applies and shows that $(\mathcal N_1,\mathcal N_2,\mathcal N_3)$ is a free family.
Grouping $\mathcal N_1$ with $\mathcal N_3$ and passing to the norm closure gives
\[
C^\ast(\mathcal Q\cup\{U_W\})\quad\text{is free from}\quad C^\ast(\{V\}).
\]
By Step~3,
\[
C^\ast(\{U_1,\dots,U_{n-1}\})\subset C^\ast(\mathcal Q\cup\{U_W\}),
\]
and freeness passes to unital subalgebras.
Hence $C^\ast(\{U_1,\dots,U_{n-1}\})$ is free from $C^\ast(\{V\})$, i.e. the set $\{U_1,\dots,U_{n-1}\}$ is free from $V$.
This completes the induction.
\end{proof}

\begin{remark}
Traciality is used twice: once inside \cref{prop:szp2}, and once in \cref{lem:conjugation}.
Faithfulness is used in \cref{lem:spectrum} to turn statements about laws into statements about spectra.
\end{remark}

\section{Free Poisson integrals and free Dirichlet mean laws}\label{sec:dirichlet}

In this section we use stochastic integrals with respect to the free Poisson process to construct free Dirichlet mean laws.

\subsection{A free Dirichlet process on a partition}

For $T>1$, normalization gives a finite-dimensional process on every partition; \cref{thm:multivariate-lukacs} supplies freeness from the total mass on admissible partitions.

\begin{definition}[Normalized free Poisson increments and admissible partitions]
\label[definition]{def:partition-dirichlet}
Let $(X_t)_{t\ge0}$ be the standard free Poisson process, let $T>1$, and let
\[
0=t_0<t_1<\cdots<t_m=T
\]
be a partition.  Since $X_T\sim\MP(T,1)$, \cref{lem:spectrum} shows that $X_T$ is positive and invertible. We define
\[
D_T\bigl((t_{j-1},t_j]\bigr)
:=X_T^{-1/2}(X_{t_j}-X_{t_{j-1}})X_T^{-1/2},
\qquad j=1,\dots,m.
\]
Each $D_T((t_{j-1},t_j])$ is positive and
\[
\sum_{j=1}^m D_T\bigl((t_{j-1},t_j]\bigr)=1.
\]

We call the partition \emph{admissible} if either $m=1$, or $m\ge2$
and the two largest block lengths among $t_j-t_{j-1}$ have sum greater than one.  
On an admissible partition, the unital $C^\ast$-algebra generated by the normalized increments is free from $C^\ast(\{X_T\})$. For $m=1$ this is trivial.  For $m\ge2$, \cref{thm:multivariate-lukacs} gives the assertion for the first $m-1$ normalized increments, and the last one belongs to the same algebra because
\[
D_T\bigl((t_{m-1},t_m]\bigr) = 1-\sum_{j=1}^{m-1}D_T\bigl((t_{j-1},t_j]\bigr).
\]
\end{definition}

\begin{remark}\label[remark]{rem:relaxed-partition}
The condition $T>1$ is sufficient to define all normalized increments.
Admissibility is the additional condition under which
\cref{thm:multivariate-lukacs} yields freeness from the total mass $X_T$.
In particular, every partition whose block lengths are all greater
than one is admissible.
By \cite[Theorem~4.3]{EHH26}, freeness from $X_T$ holds for every
partition when $T>1$.
We retain the admissibility condition below because our arguments
use \cref{thm:multivariate-lukacs}.
\end{remark}

\begin{corollary}\label[corollary]{cor:step-normalized}
Let
\[
h=\sum_{j=1}^m c_j\,\1_{(t_{j-1},t_j]},
\qquad c_j\in\R,
\]
be a real-valued step function on a partition of $[0,T]$, where $T>1$.
Put
\[
a_h:=\min_{1\le j\le m}c_j,
\qquad
b_h:=\max_{1\le j\le m}c_j.
\]
Then
\[
D_T(h):=X_T^{-1/2}\Pi_T(h)X_T^{-1/2}
=\sum_{j=1}^m c_j\,D_T\bigl((t_{j-1},t_j]\bigr)
\]
is self-adjoint and satisfies
\[
a_h\,1\le D_T(h)\le b_h\,1.
\]

If the partition is admissible, then $D_T(h)$ is free from $X_T$.
If, in addition, $h$ is non-negative, then
\[
\law\bigl(\Pi_T(h)\bigr)
=\law(X_T)\boxtimes\law\bigl(D_T(h)\bigr).
\]
\end{corollary}

\begin{proof}
The operator $D_T(h)$ is self-adjoint because the coefficients $c_j$
are real.  Since the normalized increments are positive and sum to
the unit,
\[
D_T(h)-a_h1
=\sum_{j=1}^m(c_j-a_h)
D_T\bigl((t_{j-1},t_j]\bigr)\ge0,
\]
and similarly
\[
b_h1-D_T(h)
=\sum_{j=1}^m(b_h-c_j)
D_T\bigl((t_{j-1},t_j]\bigr)\ge0.
\]
This proves the operator bounds.

If the partition is admissible, $D_T(h)$ belongs to the unital
$C^\ast$-algebra generated by the normalized increments, which is free from $C^\ast(\{X_T\})$.
When $h$ is also non-negative, $D_T(h)$ is positive, and the last identity
follows from
\[
\Pi_T(h)=X_T^{1/2}D_T(h)X_T^{1/2}
\]
and the definition of free multiplicative convolution.
\end{proof}

\subsection{The law of the integral}

The stochastic integral already gives the free compound Poisson side of the picture.

\begin{proposition}\label[proposition]{prop:integral-fcp}
Let $h:[0,T]\to[0,\infty)$ be bounded and Borel, and let $\nu_{h,T}$ be the probability measure from \cref{sec:tools}.
Then $\Pi_T(h)$ is the free compound Poisson law with rate $T$ and jump law $\nu_{h,T}$:
\[
R_{\Pi_T(h)}(z)=\frac{T}{z}\,\Psi_{\nu_{h,T}}(z).
\]
In particular, if $h(t)=F_\nu^{-1}(t/T)$, then
\[
R_{\Pi_T(h)}(z)=\frac{T}{z}\,\Psi_\nu(z).
\]
\end{proposition}

\begin{proof}
This is exactly \cref{eq:R-by-nu} and \cref{rem:quantile}.
\end{proof}

At this point we have the free Poisson version of the Wiener-gamma integral from \cite{JRY08}.  To get the analogue of the normalized Dirichlet mean, we now look at the operator $D_T(h)$ from \cref{cor:step-normalized}.

\subsection{The normalized law on a partition}

The next statement gives the analytic law of the normalized operator.
It is the free analogue of the factorization in James-Roynette-Yor.

\begin{proposition}\label[proposition]{prop:S-normalized}
Assume that $h$ is a non-negative step function on an admissible partition as in \cref{def:partition-dirichlet}, and that $h$ is not identically zero.
Let
\[
\sigma_{T,h}:=\law\bigl(D_T(h)\bigr).
\]
Then the $S$-transform of $\sigma_{T,h}$ is given by
\begin{equation}\label{eq:S-normalized}
S_{\sigma_{T,h}}(w)=\frac{T+w}{w}\,\chi_{\nu_{h,T}}\!\left(\frac{w}{T}\right)
\end{equation}
for $w$ near $0$.
\end{proposition}

\begin{proof}
Set $\mu:=\law(\Pi_T(h))$ and $\sigma:=\sigma_{T,h}$.
We use the standard relation between the $R$- and $S$-transforms,
\[
S_\mu(w)\,R_\mu\bigl(wS_\mu(w)\bigr)=1,
\]
valid for $w$ near $0$ when $\mu$ is compactly supported on $[0,\infty)$ with positive mean; see, for example, the discussion of the $S$-transform in \cite[Lecture 18]{NS06}.
Since $R_{\MP(T,1)}(z)=T/(1-z)$, this relation gives $S_{\MP(T,1)}(w)=1/(T+w)$.
By \cref{cor:step-normalized},
\[
\mu=\law(X_T)\boxtimes\sigma=\MP(T,1)\boxtimes \sigma,
\]
so, by multiplicativity of the $S$-transform,
\[
S_\mu(w)=\frac{1}{T+w}\,S_\sigma(w).
\]
On the other hand, \cref{prop:integral-fcp} says that
\[
R_\mu(z)=\frac{T}{z}\,\Psi_{\nu_{h,T}}(z).
\]
Substituting this formula into the $R$--$S$ relation gives
\[
1=S_\mu(w)\,\frac{T}{wS_\mu(w)}\,\Psi_{\nu_{h,T}}\bigl(wS_\mu(w)\bigr),
\]
hence
\[
\Psi_{\nu_{h,T}}\bigl(wS_\mu(w)\bigr)=\frac{w}{T}.
\]
Therefore
\[
wS_\mu(w)=\chi_{\nu_{h,T}}\!\left(\frac{w}{T}\right).
\]
Since $S_\mu(w)=S_\sigma(w)/(T+w)$, we obtain \cref{eq:S-normalized}.
\end{proof}

\begin{definition}[Free Dirichlet mean law]\label[definition]{def:dir-law}
Let $T>0$ and let $\nu$ be a compactly supported probability measure on $[0,\infty)$ with positive first moment.
If there exists a compactly supported probability measure $\sigma_{T,\nu}$ on $[0,\infty)$ whose $S$-transform satisfies
\begin{equation}\label{eq:S-dir-law}
S_{\sigma_{T,\nu}}(w)=\frac{T+w}{w}\,\chi_\nu\!\left(\frac{w}{T}\right)
\end{equation}
for $w$ near $0$, we call it the \emph{free Dirichlet mean law of mass $T$ associated with $\nu$}.
Such a law is unique, because a compactly supported probability measure on $[0,\infty)$ with positive mean is determined by its $S$-transform.
In this paper, existence is established when
$\nu=\nu_{h,T}$ for a non-negative step function $h$ on an
admissible partition, and also for every compactly supported
probability measure $\nu\ne\delta_0$ when $T=1$; see
\cref{cor:T1}.
Existence outside these cases is not addressed in this paper.
In the admissible step-function case, the law of the normalized
operator $D_T(h)$ is exactly $\sigma_{T,\nu_{h,T}}$.
\end{definition}

\begin{remark}
This definition is at the level of laws. For every bounded non-negative function $h$, we have the free compound Poisson law $\law(\Pi_T(h))$. For a real-valued step function on an arbitrary partition with $T>1$,
the normalized operator $D_T(h)$ is well defined by \cref{cor:step-normalized}.
In the present paper, we establish the free multiplicative
factorization and the $S$-transform identification for
non-negative step functions on admissible partitions.
These restrictions reflect the scope of the proof used here.
\end{remark}

The unit-mass case is especially simple.

\begin{corollary}\label[corollary]{cor:T1}
Let $\nu$ be a compactly supported probability measure on $[0,\infty)$.
If $\nu\ne\delta_0$, then the free Dirichlet mean law of mass $T=1$ associated with $\nu$ exists and is $\nu$ itself:
\[
\sigma_{1,\nu}=\nu.
\]
Moreover, for every such $\nu$, including $\nu=\delta_0$,
\[
\law\bigl(\Pi_1(F_\nu^{-1})\bigr)=\MP(1,1)\boxtimes \nu.
\]
\end{corollary}

\begin{proof}
If $\nu=\delta_0$, then $F_\nu^{-1}\equiv 0$, both sides of the last identity equal $\delta_0$, and there is nothing more to prove.
So assume $\nu\ne\delta_0$; then $\chi_\nu$ exists near $0$.
For $T=1$, \cref{eq:S-dir-law} becomes
\[
S_{\sigma_{1,\nu}}(w)=\frac{1+w}{w}\,\chi_\nu(w)=S_\nu(w),
\]
so $\sigma_{1,\nu}=\nu$ by the uniqueness part of \cref{def:dir-law}.

For the factorization of the integral, set $\mu:=\law\bigl(\Pi_1(F_\nu^{-1})\bigr)$.
By \cref{prop:integral-fcp},
\[
R_\mu(z)=\frac{1}{z}\,\Psi_\nu(z).
\]
Substituting this into the $R$--$S$ relation $S_\mu(w)R_\mu(wS_\mu(w))=1$ gives $\Psi_\nu\bigl(wS_\mu(w)\bigr)=w$, hence $wS_\mu(w)=\chi_\nu(w)$.
Therefore
\[
S_\mu(w)=\frac{\chi_\nu(w)}{w}
=\frac{1}{1+w}\,S_\nu(w)
=S_{\MP(1,1)}(w)\,S_\nu(w)
=S_{\MP(1,1)\boxtimes\nu}(w),
\]
using the multiplicativity of the $S$-transform in the last step.
Both $\mu$ and $\MP(1,1)\boxtimes\nu$ are compactly supported probability measures on $[0,\infty)$ with the same positive mean, so equality of $S$-transforms gives $\mu=\MP(1,1)\boxtimes\nu$.
This proof is purely at the level of laws; it does not use the operator realization of \cref{def:partition-dirichlet}, which is not available for $T=1$.
\end{proof}

In particular, for $\mu=\MP(1,1)\boxtimes\nu$ one has
\[
zR_\mu(z)=\Psi_\nu(z).
\]

\subsection{Examples}

\begin{example}[Constant integrand]
Let $h\equiv c$ on $[0,T]$, with $c>0$ and $T>1$, so that the one-block partition is admissible.  Then
\[
\Pi_T(h)=cX_T,
\qquad
R_{\Pi_T(h)}(z)=\frac{Tc}{1-cz}.
\]
The normalized factor is deterministic:
\[
D_T(h)=c\,1,
\qquad
\sigma_{T,h}=\delta_c.
\]
This is also clear from \cref{eq:S-normalized}, because
\[
\chi_{\delta_c}(u)=\frac{u}{c(1+u)}
\quad\Longrightarrow\quad
S_{\sigma_{T,h}}(w)=\frac1c.
\]
\end{example}

\begin{example}[Two-point jump law on the unit interval]\label[example]{ex:bernoulli}
Take $T=1$ and
\[
h(t)=\begin{cases}
1,&0\le t<\tfrac12,\\[1mm]
2,&\tfrac12\le t\le 1.
\end{cases}
\]
Then
\[
\nu_{h,1}=\frac12\delta_1+\frac12\delta_2
\]
and
\[
R_{\Pi_1(h)}(z)=\frac12\frac{1}{1-z}+\frac12\frac{2}{1-2z}.
\]
By \cref{cor:T1},
\[
\law\bigl(\Pi_1(h)\bigr)=\MP(1,1)\boxtimes \Bigl(\frac12\delta_1+\frac12\delta_2\Bigr).
\]
So the free Poisson integral over the unit interval is exactly the Marchenko--Pastur mixture of a two-point law.
\end{example}

\begin{remark}
The measure $\sigma_{T,\nu}$ is the free analogue of the Dirichlet mean law in \cite{JRY08}.  The formula in \cref{eq:S-dir-law} shows that it is usually different from $\nu$ when $T\ne 1$.
This is exactly what one should expect from the classical theory: the normalized factor depends on the total mass parameter.
\end{remark}

\section{Applications to random matrices}\label{sec:rm}

We now explain the matrix meaning of the previous sections.
For an $N\times N$ matrix $A$ we write
\[
\tau_N(A):=\frac1N\mathrm{Tr}(A).
\]
Let $G_{i,N}$, $i=1,\dots,n$, be independent $N\times p_i(N)$ standard complex Gaussian matrices, and set
\[
W_i^{(N)}:=\frac1N G_{i,N}G_{i,N}^\ast.
\]
Assume that
\[
\frac{p_i(N)}{N}\longrightarrow\lambda_i>0
\qquad (N\to\infty)
\]
for each $i$, and put
\[
\Lambda:=\lambda_1+\cdots+\lambda_n.
\]
Throughout the convergence statements below we assume only that $\Lambda>1$.  This is the condition needed to keep the spectrum of the
total Wishart matrix away from zero.  When, in addition, the two largest parameters have sum greater than one, the freeness conclusion of
\cref{thm:multivariate-lukacs} is available.

The family $(W_1^{(N)},\dots,W_n^{(N)})$ converges almost surely jointly
in $\ast$-distribution to a free family $(X_1,\dots,X_n)$ with
$X_i\sim\MP(\lambda_i,1)$; see \cite{HP00,CC04,MS17}.

\subsection{Wishart realization of the theory}

\begin{proposition}\label[proposition]{prop:wishart}
Assume that $\Lambda>1$, and put
\[
S_N:=W_1^{(N)}+\cdots+W_n^{(N)}.
\]
Almost surely, $S_N$ is invertible for all sufficiently large $N$.
For such $N$, define
\[
B_{i,N}:=S_N^{-1/2}W_i^{(N)}S_N^{-1/2},
\qquad i=1,\dots,n-1.
\]

Let $(\A,\tr)$ be a $C^\ast$-probability space where $\tr$ is faithful and tracial.
Let $X_1,\dots,X_n\in\A$ be a free family with $X_i\sim\MP(\lambda_i,1)$, and put
\[
V:=X_1+\cdots+X_n,
\qquad
U_i:=V^{-1/2}X_iV^{-1/2},
\quad i=1,\dots,n-1.
\]
Then
\[
(B_{1,N},\dots,B_{n-1,N},S_N)
\]
converges almost surely in $\ast$-distribution to
\[
(U_1,\dots,U_{n-1},V).
\]

If, in addition, after relabeling,
\[
\lambda_1\ge\lambda_2\ge\cdots\ge\lambda_n,
\qquad
\lambda_1+\lambda_2>1,
\]
then the unital $C^\ast$-algebra generated by
$U_1,\dots,U_{n-1}$ is free from $C^\ast(\{V\})$.
\end{proposition}

\begin{proof}
Let $\Lambda:=\lambda_1+\cdots+\lambda_n$.
By almost sure joint asymptotic $\ast$-freeness for independent Wishart matrices (Capitaine--Casalis \cite{CC04}; see also \cite[Chapter 4]{MS17} and Hiai--Petz \cite{HP00}), after intersecting full-probability events we may assume that the family $(W_1^{(N)},\dots,W_n^{(N)})$ converges in $\ast$-distribution to the free family $(X_1,\dots,X_n)$ of the statement.

We next control the inverse square root.
Since
\[
S_N=\frac1N(G_{1,N},\dots,G_{n,N})(G_{1,N},\dots,G_{n,N})^*,
\]
where the $G_{i,N}$ are the Gaussian blocks generating the Wishart matrices, $S_N$ is itself a normalized complex Wishart matrix with shape parameter
\[
p(N):=p_1(N)+\cdots+p_n(N)
\qquad\text{and}\qquad
\frac{p(N)}{N}\longrightarrow \Lambda>1.
\]
Classical edge results for sample covariance matrices imply
\[
\lambda_{\min}(S_N)\longrightarrow (\sqrt{\Lambda}-1)^2,
\qquad
\lambda_{\max}(S_N)\longrightarrow (\sqrt{\Lambda}+1)^2
\]
almost surely; see \cite{Silverstein85,BSY88}.
The quoted edge convergence is valid for complex Gaussian Wishart matrices as well; the real/complex distinction does not affect the Bai--Yin type argument in this setting.
Choose constants $c$ and $C$ such that
\[
0<c<(\sqrt{\Lambda}-1)^2<(\sqrt{\Lambda}+1)^2<C.
\]
Then, on another full-probability event, one has $\operatorname{sp}(S_N)\subset[c,C]$ for all large $N$.
The same upper-edge bound gives $\sup_{N\ge N_0}\max_i\|W_i^{(N)}\|<\infty$ almost surely after again discarding finitely many indices.

Let $(q_m)_{m\ge1}$ be polynomials such that
\[
\sup_{x\in[c,C]}\bigl|q_m(x)-x^{-1/2}\bigr|\longrightarrow0
\qquad (m\to\infty).
\]
Define
\[
B_{i,N}^{(m)}:=q_m(S_N)W_i^{(N)}q_m(S_N),\qquad i=1,\dots,n-1.
\]
For all large $N$,
\[
\|S_N^{-1/2}-q_m(S_N)\|\le \sup_{x\in[c,C]}\bigl|q_m(x)-x^{-1/2}\bigr|.
\]
Using the uniform norm bounds for the $W_i^{(N)}$, we obtain
\[
\sup_{N\ge N_0}\max_{1\le i\le n-1}\|B_{i,N}-B_{i,N}^{(m)}\|\longrightarrow0
\qquad (m\to\infty)
\]
on the chosen full-probability event.
Hence, for every fixed non-commutative polynomial $P$,
\begin{equation}\label{eq:poly-approx-N}
\lim_{m\to\infty}\,\limsup_{N\to\infty}
\Bigl|\tau_N\bigl(P(B_{1,N},\dots,B_{n-1,N},S_N)\bigr)
-\tau_N\bigl(P(B_{1,N}^{(m)},\dots,B_{n-1,N}^{(m)},S_N)\bigr)\Bigr|=0.
\end{equation}

For each fixed $m$, every $B_{i,N}^{(m)}$ is a non-commutative polynomial in $W_1^{(N)},\dots,W_n^{(N)}$.
Therefore the almost sure joint $\ast$-convergence of the Wishart family yields
\[
\tau_N\bigl(P(B_{1,N}^{(m)},\dots,B_{n-1,N}^{(m)},S_N)\bigr)
\longrightarrow
\tr\bigl(P(B_1^{(m)},\dots,B_{n-1}^{(m)},V)\bigr),
\]
where
\[
B_i^{(m)}:=q_m(V)X_iq_m(V),\qquad i=1,\dots,n-1.
\]
Now free cumulants add, so $V\sim \MP(\Lambda,1)$ and hence, by \cref{lem:spectrum},
\[
\operatorname{sp}(V)\subset[(\sqrt{\Lambda}-1)^2,(\sqrt{\Lambda}+1)^2].
\]
Therefore
\[
\|q_m(V)-V^{-1/2}\|\longrightarrow0,
\qquad
\|B_i^{(m)}-V^{-1/2}X_iV^{-1/2}\|\longrightarrow0
\qquad (m\to\infty).
\]
The limit variables are precisely those defined in the statement:
\[
U_i=V^{-1/2}X_iV^{-1/2},
\qquad i=1,\dots,n-1.
\]
For a fixed non-commutative polynomial $P$, norm convergence of each argument, together with the uniform norm bounds above, implies that $P(B_1^{(m)},\dots,B_{n-1}^{(m)},V)\to P(U_1,\dots,U_{n-1},V)$ in norm, and hence convergence after applying $\tr$.
Thus
\[
\tr\bigl(P(B_1^{(m)},\dots,B_{n-1}^{(m)},V)\bigr)
\longrightarrow
\tr\bigl(P(U_1,\dots,U_{n-1},V)\bigr).
\]
Together with \cref{eq:poly-approx-N}, this proves the asserted joint
convergence under the assumption $\Lambda>1$.
Under the additional hypothesis that the two largest parameters have
sum greater than one, the final freeness assertion follows from
\cref{thm:multivariate-lukacs}.
\end{proof}

A similar statement holds for weighted sums coming from step functions.

\begin{corollary}\label[corollary]{cor:wishart-step}
Let
\[
h=\sum_{j=1}^m c_j\,\1_{(t_{j-1},t_j]},
\qquad c_j\in\R,
\]
be a real-valued step function on a partition of $[0,T]$, where $T>1$.
Let $W_{j,N}$ be independent normalized complex Wishart matrices such
that
\[
\frac{p_j(N)}{N}\longrightarrow t_j-t_{j-1}.
\]
For all sufficiently large $N$, set
\[
S_N:=\sum_{j=1}^m W_{j,N},
\qquad
D_N(h):=S_N^{-1/2}
\Bigl(\sum_{j=1}^m c_jW_{j,N}\Bigr)S_N^{-1/2}.
\]
Put
\[
\rho_{T,h}:=\law\bigl(D_T(h)\bigr),
\qquad
a_h:=\min_{1\le j\le m}c_j,
\qquad
b_h:=\max_{1\le j\le m}c_j.
\]
Then the empirical eigenvalue law of $D_N(h)$ converges almost surely
weakly to $\rho_{T,h}$.
Moreover, the empirical laws and $\rho_{T,h}$ are supported in
$[a_h,b_h]$.

If the partition is admissible, then $D_T(h)$ is free from $X_T$.
If, in addition, $h$ is non-negative and not identically zero, then
\[
\rho_{T,h}=\sigma_{T,h},
\]
the free Dirichlet mean law from \cref{prop:S-normalized}.
\end{corollary}

\begin{proof}
Let
\[
B_{j,N}:=S_N^{-1/2}W_{j,N}S_N^{-1/2},
\qquad j=1,\dots,m.
\]
Since $\sum_{j=1}^mB_{j,N}=I_N$, one has
\[
D_N(h)
=c_mI_N+\sum_{j=1}^{m-1}(c_j-c_m)B_{j,N}.
\]
The corresponding identity holds in the free limit:
\[
D_T(h)
=c_m1+\sum_{j=1}^{m-1}(c_j-c_m)
D_T\bigl((t_{j-1},t_j]\bigr).
\]
Therefore \cref{prop:wishart} gives almost sure convergence of all
moments.

Furthermore,
\[
a_hS_N
\le \sum_{j=1}^m c_jW_{j,N}
\le b_hS_N.
\]
Conjugating by $S_N^{-1/2}$ gives
\[
a_hI_N\le D_N(h)\le b_hI_N.
\]
The same argument in the free limit gives
\[
a_h1\le D_T(h)\le b_h1.
\]
Thus all measures are supported in the common compact interval
$[a_h,b_h]$, and moment convergence on this interval implies weak
convergence.

The final assertions follow from
\cref{cor:step-normalized,prop:S-normalized}.
\end{proof}

\subsection{Signed weighted sums and numerical benchmarks}

The previous corollary separates random matrix convergence from the
positive free Dirichlet mean identification.
Arbitrary real weights give a compactly supported limiting eigenvalue
law, whereas non-negativity and admissibility yield the additional
free multiplicative factorization and $S$-transform description from
\cref{prop:S-normalized}.
The next proposition records the corresponding moment and Stieltjes
transform convergence.

\begin{proposition}[Moments and Stieltjes transforms as benchmarks]
\label[proposition]{prop:benchmark}
In the setup of \cref{cor:wishart-step}, let $\mu_N$ be the empirical
eigenvalue law of $D_N(h)$, and put
\[
a_h:=\min_{1\le j\le m}c_j,
\qquad
b_h:=\max_{1\le j\le m}c_j.
\]
Then:
\begin{enumerate}[label=\textup{(\arabic*)}]
\item for every $N$ for which $S_N$ is invertible,
\[
a_hI_N\le D_N(h)\le b_hI_N,
\]
and therefore
\[
\operatorname{supp}(\mu_N)\subset[a_h,b_h];
\]

\item the limiting law $\rho_{T,h}$ is supported on $[a_h,b_h]$;

\item for every polynomial $p$,
\[
\int p(x)\,\mu_N(\dd x)
\longrightarrow
\int p(x)\,\rho_{T,h}(\dd x)
\qquad\text{almost surely};
\]

\item if
\[
m_N(z):=\int\frac1{z-x}\,\mu_N(\dd x),
\qquad
m_{T,h}(z):=\int\frac1{z-x}\,\rho_{T,h}(\dd x),
\]
then
\[
m_N(z)\longrightarrow m_{T,h}(z)
\]
almost surely, locally uniformly on
$\C\setminus[a_h,b_h]$.
\end{enumerate}
\end{proposition}

\begin{proof}
Since
\[
a_h\sum_{j=1}^mW_{j,N}
\le
\sum_{j=1}^m c_jW_{j,N}
\le
b_h\sum_{j=1}^mW_{j,N},
\]
conjugation by $S_N^{-1/2}$ gives
\[
a_hI_N\le D_N(h)\le b_hI_N.
\]
This proves \textup{(1)}.
Item \textup{(2)} follows from the corresponding operator inequality
in the free limit, and item \textup{(3)} follows from
\cref{cor:wishart-step}.

For \textup{(4)}, fix a compact set
$K\subset\C\setminus[a_h,b_h]$ and set
\[
\delta:=\operatorname{dist}(K,[a_h,b_h])>0.
\]
For $z\in K$ and $x\in[a_h,b_h]$,
\[
\left|\frac1{z-x}\right|\le\delta^{-1},
\qquad
\left|\frac{\partial}{\partial z}\frac1{z-x}\right|
\le\delta^{-2}.
\]
Hence the family of Stieltjes transforms is equi-Lipschitz on $K$.
Weak convergence gives pointwise convergence, and a standard finite-net
argument upgrades it to local uniform convergence.
\end{proof}
\begin{remark}[Quantitative interpretation of the benchmark]\label[remark]{rem:quantitative-benchmark}
The exact finite-size rate for the nonlinear statistic $D_N(h)$ is not proved in this paper, but the available Wishart theory already explains what should be compared and why the comparison should stabilize quickly.
First, in the proof of \cref{prop:wishart} we replaced $S_N^{-1/2}$ by polynomial approximants $q_m(S_N)$.
For each fixed $m$, the resulting statistic is a non-commutative polynomial in independent Wishart matrices, so the second-order freeness theorem of Mingo and Speicher \cite{MingoSpeicher06} gives global fluctuation control for its normalized traces; in particular the natural fluctuation scale is $N^{-1}$.
Second, for ordinary sample covariance matrices, Theorem~1.1 of Bai and Silverstein \cite{BaiSilverstein04} establishes a central limit theorem for linear spectral statistics associated with test functions analytic on an open interval containing the relevant spectral region.
Third, Bai, Hu and Zhou \cite{BaiHuZhou12} proved polynomial convergence rates of the empirical spectral distribution to the Marchenko--Pastur limit, and G\"otze and Tikhomirov \cite{GoetzeTikhomirov14} obtained the sharper expected-law rate $O(N^{-1})$ under stronger assumptions.
Finally, Bloemendal, Erd\H{o}s, Knowles, Yau and Yin \cite{BEKYY14} proved an isotropic local Marchenko--Pastur law for resolvents down to scales $\Im z\ge N^{-1+\varepsilon}$ away from $0$.
Because our regime keeps the spectrum of $S_N$ uniformly separated from $0$, these results strongly support the use of low-order moments and Stieltjes transforms as the primary finite-size benchmarks for $D_N(h)$.

These results do not by themselves yield an $N^{-1}$ rate for
$D_N(h)$, because the error arising from the replacement of
$S_N^{-1/2}$ by $q_m(S_N)$ must also be controlled uniformly while the
approximation degree is allowed to vary.
\end{remark}

\begin{remark}[The square critical case]
\label[remark]{rem:square-critical}
Suppose that
\[
p_1(N)+\cdots+p_m(N)=N.
\]
Let
\[
G_N=(G_{1,N},\dots,G_{m,N}),
\]
and put
\[
C_N:=
\operatorname{diag}
\bigl(c_1I_{p_1(N)},\dots,c_mI_{p_m(N)}\bigr).
\]
Then $G_N$ is square and invertible almost surely.  If
\[
Q_N:=S_N^{-1/2}\frac{G_N}{\sqrt N},
\]
then
\[
Q_NQ_N^\ast=I_N,
\]
and hence $Q_N$ is unitary.  Consequently,
\[
D_N(h)=Q_NC_NQ_N^\ast.
\]
Thus the empirical eigenvalue law is exactly
\[
\sum_{j=1}^m\frac{p_j(N)}{N}\,\delta_{c_j}.
\]
In particular, the choice
$N=900$ and $p_1(N)=p_2(N)=p_3(N)=300$
gives the eigenvalues $-2$, $1$, and $3$ exactly, each with
multiplicity $300$.  In this case, the empirical eigenvalue law is
exactly
\[
\frac13\bigl(\delta_{-2}+\delta_1+\delta_3\bigr),
\]
so this is not a nontrivial convergence benchmark.
\end{remark}

\begin{figure}[htbp]
\centering
\includegraphics[width=.68\linewidth]{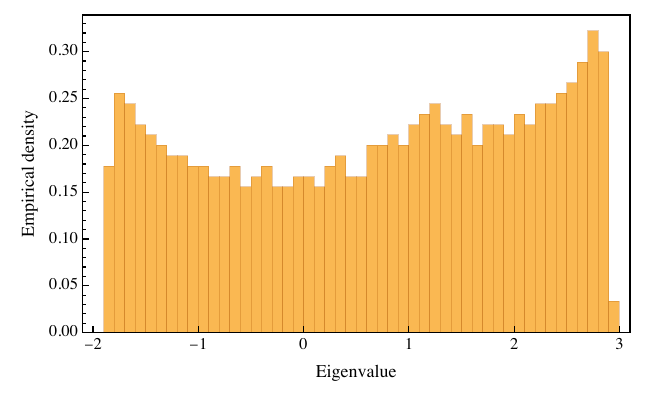}
\caption{Nontrivial signed normalized Wishart statistic with $N=900$
and $p_1(N)=p_2(N)=p_3(N)=600$.
The limiting block parameters are $2/3,2/3,2/3$, so the total
parameter is $T=2$ and the partition is admissible.}
\label{fig:signed-admissible}
\end{figure}

We next illustrate the nontrivial signed extension.
Let
\[
h=
\1_{(0,2/3]}
-2\1_{(2/3,4/3]}
+3\1_{(4/3,2]}.
\]
For $N=900$, let $W_{1,N},W_{2,N},W_{3,N}$ be independent normalized complex Wishart matrices with
\[
p_1(N)=p_2(N)=p_3(N)=600.
\]
Thus the limiting block parameters are $2/3,2/3,2/3$, the total
parameter is $T=2$, and the partition is admissible.
We consider
\[
D_N(h)
=
S_N^{-1/2}
\bigl(W_{1,N}-2W_{2,N}+3W_{3,N}\bigr)
S_N^{-1/2},
\qquad
S_N=W_{1,N}+W_{2,N}+W_{3,N}.
\]
By \cref{cor:wishart-step,prop:benchmark}, its empirical eigenvalue
law converges almost surely to $\rho_{2,h}$, with
\[
\operatorname{supp}(\rho_{2,h})\subset[-2,3].
\]
The example is outside the positive free Dirichlet mean setting, but
it is covered by the signed random matrix convergence theorem.
\Cref{fig:signed-admissible} shows one realization.

\end{document}